\documentclass[preprint,12pt]{elsarticle}

\usepackage{amsmath,amssymb}
\usepackage{amsthm}
\usepackage{enumitem}
\usepackage{url}
 \usepackage{booktabs}

\newtheorem{theorem}{Theorem}[section]
\newtheorem{lemma}[theorem]{Lemma}

\newtheorem{remark}[theorem]{Remark}

\begin{document}

\title{Tight Bounds and Extremal Structures for the Maximum Linear Arrangement of Unicyclic Graphs}

\author{Meiping Xu\corref{cor1}}
\ead{xmping@th.btbu.edu.cn}
% \cortext[cor1]{Meiping Xu}
\address{School of Mathematics and Statistics, Beijing Technology and Business University,   
    Beijing 102488, China}

\begin{abstract}
I study the Maximum Linear Arrangement (MaxLA) invariant
$S(U)=\max_{\sigma}$ $\sum_{uv\in E(U)}|\sigma(u)-\sigma(v)|$
over unicyclic graphs on $n$ vertices, and characterize the extremal graphs.
Let $M_n$ denote the maximum of $S(T)$ over all $n$-vertex trees $T$. I prove
$S(U)\le M_n+n-3$
for every unicyclic graph $U$ on $n\ge5$ vertices, and the sharp lower bound
$S(U)\ge \lfloor n^2/2 \rfloor$
for every unicyclic graph on $n\ge3$ vertices. Both bounds are tight. For $n\ge5$, the unique minimizer is the cycle $C_n$; for $n=4$, exactly two unicyclic graphs attain the lower bound; for $n=3$, the bound is attained by $C_3$. For $n\ge6$, the upper bound is attained if and only if $U$ is obtained from a balanced bistar $B_n$ by adding an edge joining two leaves attached to different centers; the extremal graph is unique up to isomorphism. For $n=5$, in addition to the general cross-leaf construction, there is one further extremal isomorphism type, described in a closing remark of the paper.
\end{abstract}

\begin{keyword}
 Extremal graph theory \sep Maximum linear arrangement \sep Unicyclic graphs \sep Graph layout
 
2020 MSC: 05C35 \sep 05C78
\end{keyword}

\maketitle

\section{Introduction}\label{sec:intro}
The Maximum Linear Arrangement (MaxLA) problem asks for a bijection
$\sigma\colon V(G)\to\{1,\dots,n\}$ maximizing
\[
S(G,\sigma)=\sum_{uv\in E(G)}|\sigma(u)-\sigma(v)|.
\]
It is a classical graph layout problem with applications in VLSI design, network addressing, and linguistics, where edge spans model dependency distance in syntactic trees \cite{diaz2002survey}.

For trees, \cite{ferrer2021jstat} established the sharp lower bound
\[
S(T)\ge \binom{n}{2}
\]
and the sharp upper bound
\[
S(T)\le M_n=\binom n2+\left\lfloor\frac{(n-2)^2}{4}\right\rfloor ,
\]
the latter attained exactly by the balanced bistar. The equality case of the lower bound, namely $S(T)=\binom{n}{2}$ iff $T$ is a star tree, is characterized by \cite{xu2026bounds}. For cycles, $S(C_n)=\lfloor n^2/2\rfloor$ is a classical result; see \cite{diaz2002survey}.

\paragraph{Related work.}
MaxLA has been studied algorithmically on various graph classes:
\cite{alemany2026maxla} provide exact and approximation algorithms for broad families of graphs,
while \cite{alemany2024planar} resolve planar and projective variants on trees,
where caterpillar trees are the extremal structures.
These contributions focus on algorithmic complexity and constrained labeling variants.
In contrast, I determine the exact minimum and maximum values of $S(U)$
over all unicyclic graphs of order $n$, together with the corresponding extremal graphs.

In this paper I settle the MaxLA problem for unicyclic graphs.

My main results are:
\begin{enumerate}[label=(\roman*)]
\item For every unicyclic graph $U$ on $n\ge5$ vertices,
\[
S(U)\le M_n+n-3.
\]
\item For every unicyclic graph $U$ on $n\ge3$ vertices,
\[
S(U)\ge \lfloor n^2/2 \rfloor.
\]
For $n\ge5$, equality holds if and only if $U=C_n$.
\item For $n\ge6$, the upper bound is attained exactly by balanced bistars with an added edge between two leaves attached to different centers, unique up to isomorphism. The order $n=5$ has one additional extremal type, and the orders $n=3,4$ are exceptional for uniqueness.
\item Exhaustive computation for all $n\le12$ confirms these statements.
\end{enumerate}

The proof of the upper bound uses a cycle-edge gap lemma and a deletion argument. The lower bound is proved by the averaging principle: for even cycles I use the bipartition block labeling; for odd cycles I use a constrained block labeling with three fixed vertices and a degree-based correction.

\section{Preliminaries}

\begin{lemma}[Tree upper bound and equality]\label{lem:tree-bound}
For every tree $T$ on $n$ vertices,
\[
S(T)\le M_n=\binom n2+\left\lfloor\frac{(n-2)^2}{4}\right\rfloor .
\]
Equality holds if and only if $T$ is a balanced bistar.

Moreover, in any optimal labeling of a balanced bistar on $n\ge6$ vertices, after swapping the two centers if necessary, the centers receive labels $1$ and $n$, and the vertices with labels $k>(n+1)/2$ are attached to the center labeled $1$, and those with labels $k<(n+1)/2$ are attached to the center labeled $n$ (when $n$ is odd, the midpoint label $(n+1)/2$ may be attached to either center). In particular, the pairs of labels with difference exactly $n-3$ are
\[
\{1,n-2\},\qquad \{2,n-1\},\qquad \{3,n\};
\]
the first and third pairs are tree edges, while $\{2,n-1\}$ is a cross-leaf non-edge.
\end{lemma}
\begin{proof}
Root an optimal labeling $\sigma$ of $T$ at the vertex labeled $1$. For each $k\in\{2,\dots,n\}$, let $p(k)$ be the label of the parent of the vertex labeled $k$. Each tree edge is counted exactly once, so
\[
S(T,\sigma)=\sum_{k=2}^n |k-p(k)|
\le \sum_{k=2}^n \max\{k-1,n-k\}
=\binom n2+\left\lfloor\frac{(n-2)^2}{4}\right\rfloor .
\]
For equality, every $k$ must be adjacent to a farthest endpoint: $p(k)=1$ when $k-1\ge n-k$, and $p(k)=n$ when $n-k\ge k-1$; at the midpoint either endpoint may be chosen. Thus every vertex other than $1$ has parent $1$ or $n$, so all edges are incident to $1$ or $n$. Since $p(n)=1$, the edge $1n$ is present, and the farthest rule splits the remaining vertices into two leaf sets of sizes as equal as possible. Hence $T$ is a balanced bistar. Conversely, the balanced bistar attains the bound by the same rule.

The second assertion follows from the same farthest rule: for $n\ge6$, the labels $2,3$ are below $(n+1)/2$ and hence are attached to the center labeled $n$, while $n-2,n-1$ are above $(n+1)/2$ and hence are attached to the center labeled $1$. Thus $(1,n-2)$ and $(3,n)$ are tree edges, whereas $(2,n-1)$ joins leaves attached to different centers and is not an edge.
\end{proof}

\begin{remark}[Tree lower bound and its equality case]\label{rem:tree-lower}
For every tree $T$ on $n$ vertices,
\[
S(T)\ge \binom{n}{2},
\]
with equality if and only if $T$ is a star tree. The sharp lower bound goes back to \cite{ferrer2021jstat}; the equality characterization follows from \cite{xu2026bounds}.
\end{remark}

\begin{lemma}[Cycle-edge gap]\label{lem:cycle-edge-gap}
Let $n\ge4$, and let $C$ be a cycle whose vertices receive distinct labels from $\{1,\dots,n\}$. Then there exists an edge $xy\in E(C)$ such that
\[
|\sigma(x)-\sigma(y)|\le n-3.
\]
\end{lemma}
\begin{proof}
Suppose otherwise, then every edge of $C$ has span at least $n-2$. The pairs in $[n]$ with difference at least $n-2$ are exactly
\[
\{1,n\},\qquad \{1,n-1\},\qquad \{2,n\}.
\]
As a graph on the labels $\{1,2,n-1,n\}$, these three pairs form the path
\[
2\sim n\sim 1\sim (n-1).
\]
A path contains no cycle, contradicting that $C$ is a cycle.
\end{proof}

\begin{lemma}[Deletion]\label{lem:deletion}
Let $U$ be a unicyclic graph on $n\ge4$ vertices. Then there exists an edge $e$ on the unique cycle of $U$ such that, with $T=U-e$,
\[
S(U)\le S(T)+n-3.
\]
Moreover, if $S(U)=M_n+n-3$, then there exist an optimal labeling $\sigma$ of $U$ and a cycle edge $e=xy$ with $|\sigma(x)-\sigma(y)|\le n-3$ such that, with $T=U-e$, one has $S(T,\sigma)=M_n$ and $|\sigma(x)-\sigma(y)|=n-3$.
\end{lemma}
\begin{proof}
Take an optimal labeling $\sigma$ of $U$. By Lemma~\ref{lem:cycle-edge-gap}, choose a cycle edge $e=xy$ with $|\sigma(x)-\sigma(y)|\le n-3$. Then
\[
S(U,\sigma)=S(T,\sigma)+|\sigma(x)-\sigma(y)|
\le S(T,\sigma)+n-3\le S(T)+n-3.
\]
Taking the maximum over all labelings of $U$ gives $S(U)\le S(T)+n-3$. If equality $S(U)=M_n+n-3$ holds, then for this chosen optimal labeling $\sigma$ and cycle edge $e$, every inequality in the chain
\[
S(U)=S(U,\sigma)\le S(T,\sigma)+n-3\le S(T)+n-3\le M_n+n-3=S(U)
\]
must be an equality, so $S(T,\sigma)=M_n$ and $|\sigma(x)-\sigma(y)|=n-3$.
\end{proof}

\section{The sharp lower bound}

\begin{theorem}\label{thm:lower}
Let $U$ be a unicyclic graph on $n\ge3$ vertices. Then
\[
S(U)\ge \lfloor n^2/2 \rfloor.
\]
For $n\ge5$, equality holds if and only if $U=C_n$. For $n=4$, exactly two unicyclic graphs attain the bound, namely $C_4$ and the triangle with one pendant vertex. For $n=3$, the bound is attained by $C_3$.
\end{theorem}
\begin{proof}
If $U=C_n$, the equality $S(C_n)=\lfloor n^2/2 \rfloor$ is classical.

Assume now that $U\ne C_n$ and $n\ge5$. I show that $S(U)>\lfloor n^2/2\rfloor$.

\emph{Even cycle.}
Suppose the unique cycle of $U$ has even length. Then $U$ is bipartite with parts $A,B$; write $a=|A|$, $b=|B|$. Assign the labels $\{1,\dots,a\}$ bijectively to $A$ and $\{a+1,\dots,n\}$ bijectively to $B$, choosing the permutations uniformly and independently. Every edge of $U$ joins $A$ to $B$, so for every edge $uv$ with $u\in A$, $v\in B$,
\[
\mathbb E\big[|\sigma(u)-\sigma(v)|\big]
=\frac{(a+1)+n}{2}-\frac{a+1}{2}=\frac n2.
\]
Since $U$ has $n$ edges,
\[
\mathbb E[S(U,\sigma)]=n\cdot\frac n2=\frac{n^2}{2}.
\]
Because $U\ne C_n$, some cycle vertex has degree $>2$. Without loss of generality, assume $p\in A$. If there exists $q\in A$ with $d(q)\ne d(p)$, then there are two vertices in the same part with different degrees. Otherwise every vertex in $A$ has degree $d(p)>2$; then $A$ contains no leaf, so a leaf of $U$ lies in $B$. Also $B$ contains a cycle vertex of degree at least $2$, so $B$ contains both a vertex of degree $1$ and a vertex of degree at least $2$. Thus in either case there exist two vertices $p,q$ in the same part with $d(p)\ne d(q)$.

For a block labeling $\sigma$, every edge joins $A$ to $B$ and all labels in $A$ are smaller than all labels in $B$, hence
\[
S(U,\sigma)=\sum_{v\in B}d(v)\sigma(v)-\sum_{u\in A}d(u)\sigma(u).
\]
Swapping the labels of $p$ and $q$ changes only the terms involving $p,q$, and the absolute change is
\[
|S(U,\sigma')-S(U,\sigma)|
=|d(p)-d(q)|\,|\sigma(p)-\sigma(q)|\ne0.
\]
Thus the values of $S(U,\sigma)$ over the block labelings are not all equal. Since their average is $n^2/2$, some labeling satisfies $S(U,\sigma^*)>n^2/2$. Hence $S(U)>\lfloor n^2/2\rfloor$.

\emph{Odd cycle.}
Suppose now that the unique cycle of $U$ has odd length. Let $u$ be a vertex of maximum degree among the vertices of the unique cycle, and let $v,w$ be its two cycle neighbors chosen so that $d(v)\le d(w)$. Write $d_x=d_U(x)$ for the degree of $x$ in $U$. Then
\[
d_u\ge d_w\ge d_v\ge2.
\]
Since $U\ne C_n$, I also have $d_u\ge3$.

Delete the edge $uv$, obtaining a tree $T=U-uv$. The remaining cycle path from $u$ to $v$ has even length, so $u,v$ lie in the same part of the bipartition of $T$; $w$ lies in the other part. Let $V(T)=A\sqcup B$ with $u,v\in A$ and $w\in B$, and write $a=|A|$, $b=|B|$, so $a+b=n$, $a\ge2$. Since every neighbor of $u$ in $T$ lies in $B$, I have $b\ge d_T(u)=d_u-1\ge2$.

Fix
\[
\sigma(u)=1,\qquad \sigma(v)=a,\qquad \sigma(w)=n.
\]
Assign the labels $\{1,\dots,a\}$ to $A$ and $\{a+1,\dots,n\}$ to $B$; permute the remaining labels uniformly within $A\setminus\{u,v\}$ and within $B\setminus\{w\}$. Set
\[
\alpha=\frac{a+1}{2},\qquad
\beta=\frac{a+n}{2}.
\]
These are the means of the remaining labels in $A$ and $B$, respectively; when $a=2$, the set $A\setminus\{u,v\}$ is empty, so $\alpha$ is interpreted as a formal reference value and no permutation is performed in $A$. The algebraic calculation below remains valid in this case.

Each of the $n-1$ tree edges joins $A$ to $B$. Using $\alpha,\beta$ as reference values, the expected tree-edge sum is
\[
(n-1)(\beta-\alpha)
-d_T(u)(1-\alpha)
-d_T(v)(a-\alpha)
+d_T(w)(n-\beta).
\]
Adding the restored edge $uv$, whose span is $a-1$, gives
\[
\mathbb E[S(U,\sigma)]
=(n-1)(\beta-\alpha)
-d_T(u)(1-\alpha)
-d_T(v)(a-\alpha)
+d_T(w)(n-\beta)
+(a-1).
\]
Now $\beta-\alpha=(n-1)/2$, $1-\alpha=-(a-1)/2$, $a-\alpha=(a-1)/2$, and $n-\beta=b/2$. Also
\[
d_T(u)=d_u-1,\qquad d_T(v)=d_v-1,\qquad d_T(w)=d_w.
\]
Hence
\[
\begin{aligned}
\mathbb E[S(U,\sigma)]
&=\frac{(n-1)^2}{2}
+\frac{a-1}{2}(d_T(u)-d_T(v))
+\frac b2 d_w+(a-1)\\
&=\frac{n^2-1+(a-1)(d_u-d_v)+b(d_w-2)}{2}.
\end{aligned}
\]
I claim the numerator is at least $n^2+1$.

If $d_w\ge3$, then $b\ge2$ and $d_w-2\ge1$, so
\[
b(d_w-2)\ge2;
\]
the other terms are nonnegative because $d_u\ge d_v$ and $a-1\ge1$.

If $d_w=2$, then $d_v=2$ by $d_v\le d_w$, and $d_u\ge3$ because $U\ne C_n$.
\begin{itemize}
\item If $a\ge3$, then $(a-1)(d_u-d_v)\ge2\cdot1=2$.
\item If $a=2$, then $A=\{u,v\}$. In the tree $T$, the sum of the degrees of the vertices in $A$ equals the number of tree edges, so
\[
d_T(u)+d_T(v)=n-1.
\]
Since $d_T(v)=d_v-1=1$ and $d_T(u)=d_u-1$, I get $d_u=n-1$, hence
\[
d_u-d_v=(n-1)-2=n-3\ge2
\]
because $n\ge5$. Thus $(a-1)(d_u-d_v)=n-3\ge2$.
\end{itemize}
In both cases the numerator is at least $n^2+1$, so
\[
\mathbb E[S(U,\sigma)]\ge\frac{n^2+1}{2}>\frac{n^2}{2}.
\]
By the averaging principle some labeling has value $>n^2/2$, and therefore
\[
S(U)> \lfloor n^2/2 \rfloor.
\]
This proves strict inequality for all $U\ne C_n$ with $n\ge5$.

Finally, for $n=3$ the only unicyclic graph is $C_3$, with $S(C_3)=4=\lfloor9/2\rfloor$. For $n=4$, the two unicyclic graphs are $C_4$ and the triangle with one pendant vertex, and a direct check gives $S=8=\lfloor16/2\rfloor$ for both.
\end{proof}

\section{The upper bound and extremal graphs}

\begin{theorem}\label{thm:upper}
Let $U$ be a unicyclic graph on $n\ge5$ vertices. Then
\[
S(U)\le M_n+n-3.
\]
For $n\ge6$, equality holds if and only if $U$ is obtained from a balanced bistar by adding an edge joining a leaf attached to one center to a leaf attached to the other center; the extremal graph is unique up to isomorphism.
\end{theorem}
\begin{proof}
Take an optimal labeling $\sigma$ of $U$. By Lemma~\ref{lem:cycle-edge-gap}, choose a cycle edge $e=xy$ with $|\sigma(x)-\sigma(y)|\le n-3$, and set $T=U-e$. Then
\[
S(U)=S(T,\sigma)+|\sigma(x)-\sigma(y)|
\le S(T)+n-3\le M_n+n-3.
\]
Suppose $n\ge6$ and equality holds. Then every inequality in the chain above must be an equality for the chosen $\sigma$ and $e$; in particular,
\[
S(T,\sigma)=M_n,\qquad |\sigma(x)-\sigma(y)|=n-3.
\]
By Lemma~\ref{lem:tree-bound}, $T$ is a balanced bistar, and in its optimal labeling (after swapping the two centers if necessary) the pairs with difference $n-3$ are
\[
\{1,n-2\},\qquad \{2,n-1\},\qquad \{3,n\}.
\]
The pairs $\{1,n-2\}$ and $\{3,n\}$ are already tree edges of the balanced bistar. Since $U$ is simple and $T=U-e$, the edge $e$ does not belong to $E(T)$; in particular, $e$ is not one of the tree edges $\{1,n-2\}$ or $\{3,n\}$. Hence $e$ must be the pair $\{2,n-1\}$, which joins a leaf attached to one center to a leaf attached to the other. Thus $U$ is obtained from a balanced bistar by adding a cross-leaf edge.

Conversely, let $U$ be obtained from a balanced bistar $B_n$ by adding an edge between a leaf in each of the two leaf sets. By permuting leaves within each set, choose an optimal labeling of $B_n$ in which those two leaves receive labels $2$ and $n-1$ (which is possible by Lemma~\ref{lem:tree-bound}). Adding this edge increases the sum by $n-3$, so
\[
S(U)\ge S(B_n)+n-3=M_n+n-3.
\]
Together with the upper bound, equality holds. Uniqueness up to isomorphism follows from the uniqueness of the balanced bistar and the fact that all leaves within each set are symmetric.
\end{proof}

\begin{remark}[Small cases]\label{rem:small}
For $n=4$, $M_n=7$ and $M_n+1=8$; both unicyclic graphs on four vertices attain $8$.

For $n=5$, $M_n=12$, so the upper bound is $14$. A direct check of the five unicyclic isomorphism types on five vertices gives the following maxima:
\begin{enumerate}[label=(\arabic*)]
\item $C_5$: $S=12$.
\item $C_4$ with a pendant leaf: $S=14$.
\item Triangle with a path of length $2$ attached: $S=13$.
\item Triangle with two pendant leaves at distinct vertices: $S=14$.
\item Triangle with two pendant leaves at the same vertex: $S=13$.
\end{enumerate}
Thus exactly two graphs attain $14$: $C_4$ with a pendant leaf, and the triangle with two pendant leaves at distinct vertices. The first is the $n=5$ instance of the general cross-leaf construction; the second is the additional extremal type. For $n\ge6$ no additional type exists by Theorem~\ref{thm:upper}.
\end{remark}

\section{Computational verification}\label{sec:verification}
I verified the bounds, the equality characterizations, and the lower-bound uniqueness by exhaustive computation over all unicyclic graphs on $n\le12$ vertices. The results are summarized in Table~\ref{tab:verification}.

All unicyclic graphs on $n\le12$ vertices were generated with \texttt{geng} (nauty) and filtered to connected graphs with exactly $n$ edges.

For each graph, $S(U)$ was computed exactly by the subset-cut recurrence
\[
F(\varnothing)=0,\qquad
F(X)=|\partial X|+\max_{x\in X}F(X\setminus\{x\}),
\]
which is equivalent to maximizing $\sum_i|\partial X_i|$ over prefix sets of a vertex ordering.
 
 At each partial labeling, let $F$ be the set of free labels and $E_{\mathrm{rem}}$ the edges not yet fully labeled. For an edge with one labeled endpoint $u$ and one free endpoint, its contribution is at most $\max_{\ell\in F}|\sigma(u)-\ell|$; for an edge with both endpoints free, it is at most $\max F-\min F$. Summing these bounds over $E_{\mathrm{rem}}$ and adding the fixed partial sum gives a valid upper bound used to prune the search.

\begin{table}[htbp]
\centering
\caption{Exhaustive verification. Columns: order $n$; number of unicyclic graphs (OEIS A001429); minimum and maximum of $S$; number of graphs attaining the lower bound $\lfloor n^2/2\rfloor$.}\label{tab:verification}
\begin{tabular}{ccccc}
\toprule
$n$ & \# unicyclic graphs & $\min_U S(U)$ & $\max_U S(U)$ & \# minimizers \\
\midrule
3  & 1    & 4   & 4   & 1 \\
4  & 2    & 8   & 8   & 2 \\
5  & 5    & 12  & 14  & 1 \\
6  & 13   & 18  & 22  & 1 \\
7  & 33   & 24  & 31  & 1 \\
8  & 89   & 32  & 42  & 1 \\
9  & 240  & 40  & 54  & 1 \\
10 & 657  & 50  & 68  & 1 \\
11 & 1806 & 60  & 83  & 1 \\
12 & 5026 & 72  & 100 & 1 \\
\bottomrule
\end{tabular}
\end{table}

All computed values match the theoretical bounds. For $n\ge5$, all computed maxima satisfy
\[
\max_U S(U)=M_n+n-3,
\]
consistent with Theorem~\ref{thm:upper}. For $n=3$ the bound is attained by $C_3$; for $n=4$ there are two minimizers; for $n\ge5$ the unique minimizer is $C_n$.
The verification program and data are provided as supplementary material.

\section{Conclusion}
I proved the upper bound $M_n+n-3$ for the MaxLA sum of unicyclic graphs on $n\ge5$ vertices, together with its equality characterization for $n\ge6$. I also proved the sharp lower bound $\lfloor n^2/2\rfloor$ for all unicyclic graphs on $n\ge3$ vertices, with $C_n$ as the unique minimizer for $n\ge5$. The lower-bound proof uses the averaging principle with block labelings; for odd cycles, fixing three vertices and correcting the block means yields the required strict inequality. The extremal graphs show the expected contrast: cycles minimize MaxLA, while balanced bistars with a cross-leaf edge maximize it.

\section*{Acknowledgements}
The author would like to thank Professor Jianhua Tu and Jian Yu for their valuable suggestions and helpful discussions on this work.

\section*{Data Availability}
The verification program and the full output data for $n\le12$ are provided as supplementary material.

\section*{Conflict of interest}
The author declares that there is no conflict of interest.

%
%\noindent\textbf{Funding}
%The author received no specific funding for this work.

\end{document}